\documentclass[11pt]{amsart}

\usepackage[a4paper,margin=28mm]{geometry}
\usepackage{amsmath,amsthm,amssymb}
\usepackage{enumitem}
\usepackage[hidelinks]{hyperref}

\newtheorem{theorem}{Theorem}[section]
\newtheorem{proposition}[theorem]{Proposition}
\newtheorem{lemma}[theorem]{Lemma}
\newtheorem{corollary}[theorem]{Corollary}
\theoremstyle{definition}
\newtheorem{definition}[theorem]{Definition}
\newtheorem{problem}[theorem]{Problem}
\theoremstyle{remark}
\newtheorem{remark}[theorem]{Remark}
\numberwithin{equation}{section}

\newcommand{\cP}{\mathcal{P}}
\newcommand{\cL}{\mathcal{L}}
\newcommand{\om}{\omega}
\newcommand{\ot}{\otimes}
\DeclareMathOperator{\spn}{span}

\DeclareMathOperator{\im}{Im}
\DeclareMathOperator{\SL}{SL}

\DeclareMathOperator{\ad}{ad}
\DeclareMathOperator{\HDP}{HDP}

\setlist[enumerate,1]{label=\textup{(\alph*)},leftmargin=*}

\title[The quadratic homogeneous dependence problem]
{Quadratic homogeneous dependence problem and simple commutative Engel algebras}

\author{Altyngul Naurazbekova}
\address{L.N. Gumilyov Eurasian National University, Astana, 010008, Kazakhstan}
\email{naurazbekova82@gmail.com}

\author{Ualbai Umirbaev}
\address{Department of Mathematics, Wayne State University, Detroit, MI 48202, USA;
Center for Theoretical and Applied Algebra, Al-Farabi Kazakh National University,
Almaty, 050040, Kazakhstan}
\email{umirbaev@wayne.edu}


\begin{document}

\begin{abstract}
Let $K$ be a field of characteristic zero. We construct a quadratic homogeneous polynomial map
$F\colon K^{15}\to K^{15}$ whose Jacobian matrix is nilpotent and whose components are linearly
independent over $K$. This gives a negative answer to the homogeneous dependence problem in degree
two, the only degree in which it remained open. The commutative algebra $A_F$  with the multiplication
$z\cdot z=F(z)$ is a simple finite-dimensional Engel algebra; hence finite-dimensional commutative
Engel algebras need not be solvable. The algebra $A_F$  is not a nilalgebra. Moreover, no iterate $F^{\circ m}$ is zero, and there is an integer point whose orbit under $F$ never reaches zero.
\end{abstract}

\maketitle

\section{Introduction}\label{sec:intro}

Throughout the paper, $K$ is a field of characteristic zero. For a polynomial map
$H=(H_1,\ldots,H_n)\colon K^n\to K^n$ we denote by $JH=(\partial H_i/\partial x_j)$ its Jacobian
matrix and by $H^{\circ m}$ its $m$-fold composition with itself. We are concerned with two problems of
different origin, one from affine algebraic geometry and one from the theory of nonassociative algebras,
and with the point at which they meet.

\subsection{The homogeneous dependence problem}
\begingroup\emergencystretch=1em
Bass, Connell and Wright \cite{BCW} and Yagzhev \cite{Yagzhev80} proved that the Jacobian Conjecture
holds in all dimensions if and only if every polynomial map of the form $x-H(x)$, where $H$ is
homogeneous of degree three and $JH$ is nilpotent, is invertible. For homogeneous $H$ of degree at least
two, nilpotence of $JH$ is equivalent to $\det J(x-H)=1$. These reductions made homogeneous maps with nilpotent Jacobian matrices an
object of study in their own right, and led to the following question; see
\cite[Problem~7.1.5]{Essen00}.
\par\endgroup

\begin{problem}[Homogeneous dependence problem, $\HDP(d)$]\label{prob:hdp}
Let $H=(H_1,\ldots,H_n)$ be a homogeneous polynomial map of degree $d\ge 2$ such that $JH$ is nilpotent.
Are $H_1,\ldots,H_n$ linearly dependent over $K$?
\end{problem}

An affirmative answer means that, after a linear change of coordinates, one component of $H$ is zero, so that
one may argue by induction on the dimension. For quadratic maps the question goes back to K.~Rusek; see the introduction
of \cite{deBondt06}.

Many affirmative results are known. The components are linearly dependent if $JH$ has rank at most
one \cite{BCW}. The problem has an affirmative answer in dimension three for every degree, by de Bondt and
van den Essen \cite{BondtEssen05}. In dimension four it was settled for quadratic maps by Meisters and
Olech \cite{MeistersOlech91}, who proved that $JH$ is then even strongly nilpotent, and for cubic maps by
Hubbers \cite{Hubbers94}; a recent preprint of Wang and Yan \cite{WangYan26} treats all degrees in dimension
four. For quadratic maps the answer is also affirmative in dimension five, by de Bondt
\cite{deBondt09} and Sun \cite{Sun14}, and for $JH$ of rank at most two \cite{BondtYan14} and at most four
\cite{deBondt17}; we refer to \cite{YanBondt19} for an account of these cases.

In general the answer is negative. The first homogeneous counterexamples were found by de Bondt
\cite{deBondt06}. They have degree six in dimension five, degrees four and five in every dimension $n\ge 6$, and
degree three in every dimension $n\ge 10$. Cubic counterexamples in dimension nine were given by
Zampieri \cite{Zampieri08} and de Bondt \cite{deBondt09}, and a cubic linear one, in dimension $53$, in
\cite{deBondt07}. As noted in \cite{Umirbaev19}, these works give a negative solution of $\HDP(d)$ for all $d\ge 3$. Degree two was
left open there, and none of the known counterexamples is quadratic.

The quadratic case is special for two reasons. First, by a theorem of Wang \cite{Wang80}, a quadratic
polynomial map with nonzero constant Jacobian determinant is always invertible. Thus, if $H$ is quadratic and homogeneous and
$JH$ is nilpotent, then $x-H$ is an automorphism. No such result holds in degree three. The Jacobian Conjecture has
recently been refuted in dimension three by a counterexample announced by Alp\"oge \cite{Alpoge26}; see also \cite{Gao26}.
By the reduction quoted above, there exist cubic homogeneous maps $H$ with nilpotent Jacobian matrix, in
some higher dimension, for which $x-H$ is not invertible. In degree two, therefore, the dependence problem is a question
about the structure of a well-behaved class of automorphisms and is not tied to a failure of
invertibility. The second reason is the connection with Albert's problem, to which we now turn.

\subsection{Albert's problem}
An algebra is \emph{power-associative} if each of its elements generates an associative subalgebra. It is a
\emph{nilalgebra} if each of its elements generates a nilpotent subalgebra. Finite-dimensional associative, alternative and
Jordan nilalgebras are nilpotent \cite{ZSSS}. In his fundamental paper \cite{Albert48}, Albert studied
power-associative algebras in general, and it was conjectured that finite-dimensional commutative power-associative nilalgebras are nilpotent.
Gerstenhaber and Myung \cite{GerstenhaberMyung75} confirmed this in dimensions at most four, but
Suttles \cite{Suttles72} found a five-dimensional commutative power-associative nilalgebra which is
not nilpotent. Suttles' algebra is solvable, and the question was reformulated as follows; see
\cite[Problem~1.1]{Dniester}.

\begin{problem}[Albert's problem]\label{prob:albert}
Is every finite-dimensional commutative power-associative nilalgebra over $K$ solvable?
\end{problem}

Equivalently, do simple finite-dimensional commutative power-associative nilalgebras exist? The problem is open.
Affirmative answers are known in small dimensions: six \cite{CorreaHentzelPeresi03}, seven
\cite{CHJP05}, eight \cite{CorreaJulca09}, and nine \cite{QuinteroGutierrez18}. They are also known when the
nilindex is large compared with the dimension $n$: for nilindex $n-1$ and $n-2$ in \cite{CHJP05}, and for
nilindex $n-3$ over the complex numbers in \cite{QuinteroGutierrez17}. See \cite{Gutierrez04} for further
results on the structure of these algebras and \cite{GutierrezGarcia16} for a survey.

A basic tool in this area is due to Gerstenhaber \cite{Gerstenhaber60}: in characteristic zero,
if $A$ is a commutative nilalgebra of bounded index, then every multiplication operator
$L_x\colon a\mapsto xa$ is nilpotent. We call a finite-dimensional commutative algebra with
this property an \emph{Engel algebra}. In finite dimension this gives the inclusions
\[
\{\text{power-associative nilalgebras}\}\subset
\{\text{nilalgebras}\}\subset
\{\text{Engel algebras}\}
\]
for commutative algebras, and Albert's problem has a natural version for each of the three classes:
\begin{enumerate}[label=\textup{(\Roman*)}]
\item\label{I} Is every finite-dimensional commutative power-associative nilalgebra solvable?
\item\label{II} Is every finite-dimensional commutative nilalgebra solvable?
\item\label{III} Is every finite-dimensional commutative Engel algebra solvable?
\end{enumerate}
An affirmative answer to \ref{III} would imply one for \ref{II}, which in turn would imply one for \ref{I}. Question \ref{II} has an
affirmative answer in dimensions at most seven \cite{Gutierrez04,Gutierrez10}. Partial results on \ref{III}
concern Engel identities of small degree. Correa and Hentzel \cite{CorreaHentzel09} proved that finitely generated commutative algebras
with the identity $x(x(xy))=0$ are solvable, and Guti\'errez Fern\'andez \cite{Gutierrez09} proved that the
finite-dimensional ones are nilpotent.

\subsection{Polarization algebras: the link between the two problems}
Let $H\colon V\to V$ be a homogeneous polynomial map of degree $d$ on a finite-dimensional vector space $V$.
There is a unique symmetric $d$-linear map $B$ on $V$ with $B(x,\ldots,x)=H(x)$, and $A_H=(V,B)$ is
called the \emph{polarization algebra} of $H$. This point of view has its origin in the work of Dru\.zkowski and
Rusek \cite{DruzkowskiRusek85}, Yagzhev \cite{Yagzhev80,Yagzhev00} and Gorni and Zampieri
\cite{GorniZampieri96} on the Jacobian Conjecture; it was developed systematically in \cite{Umirbaev19}. The dictionary is
as follows. The matrix $JH$ is nilpotent if and only if $A_H$ is Engel, and the components of $H$ are linearly
independent if and only if $A_H$ is perfect, that is, spanned by its products. It follows
\cite[Theorem~1]{Umirbaev19} that
\begin{equation}\label{eq:equiv}
\begin{gathered}
\HDP(d)\ \text{has an affirmative answer if and only if all}\\
\text{finite-dimensional symmetric $d$-ary Engel algebras are solvable.}
\end{gathered}
\end{equation}
For $d=2$ the right-hand side is precisely question \ref{III}. \emph{The quadratic homogeneous dependence problem and the
Engel version of Albert's problem are thus the same question}, and an affirmative answer would have solved Albert's
problem. In the other direction, a counterexample to Albert's problem would produce a quadratic counterexample to the dependence
problem. It was suggested in \cite[Section~4]{Umirbaev19} to look for quadratic
counterexamples starting from Suttles' algebra; the construction given here realizes this suggestion.

Two further questions of \cite[Section~5]{Umirbaev19} are relevant here. If $A_H$ is solvable, then $H^{\circ m}=0$ for some
$m$. Problem~3 there asks whether nilpotence of $JH$, together with $H(0)=0$, already implies that $H$ is
nilpotent under composition. Problem~2 is the corresponding question for a single
orbit: is every element $x$ of a finite-dimensional symmetric Engel algebra \emph{weak nil}, i.e.\ is $H^{\circ m}(x)=0$ for some $m$?

\subsection{Results}
Our main result is the following.

\begin{theorem}\label{thm:main}
Over every field $K$ of characteristic zero there is a quadratic homogeneous polynomial map
$F\colon K^{15}\to K^{15}$ with integer coefficients such that
\begin{enumerate}
\item the matrix $JF$ is nilpotent, and $x-F(x)$ is a polynomial automorphism;
\item the components $F_1,\ldots,F_{15}$ are linearly independent over $K$;
\item the commutative polarization algebra $A_F$ is a simple Engel algebra;
\item $F^{\circ m}\neq 0$ for all $m\ge 1$; more precisely, there is a point $z_*\in\mathbb{Z}^{15}$
such that $F^{\circ m}(z_*)\ne 0$ for all $m\ge 1$.
\end{enumerate}
\end{theorem}

The map $F$ is written out in \eqref{eq:explicit}. From the theorem we draw the following consequences.
\begin{itemize}[leftmargin=*]
\item By (a) and (b), $\HDP(2)$ has a negative answer. Together with the known results for $d\ge 3$ this shows that
the homogeneous dependence problem has a negative answer in every degree $d\ge 2$.
\item By (c), question \ref{III} has a negative answer in a strong form: there are \emph{simple} finite-dimensional
commutative Engel algebras. Hence nilpotence of the operators $L_x$ alone cannot
yield a positive solution of Albert's problem; one has to use nilpotence of the one-generated subalgebras, or
power-associativity, in an essential way.
\item By (d), Problems~2 and~3 of \cite{Umirbaev19} have negative answers already for quadratic maps. The
same property shows that $A_F$ is not a nilalgebra (Corollary~\ref{cor:notnil}). Thus $A_F$ is \emph{not} a counterexample to
\ref{II} or to Albert's problem \ref{I}, and both of these questions remain open.
\end{itemize}

We attach some importance to the way in which $F$ is obtained. The tensor product of two anticommutative
algebras is commutative, so squaring in such a product is a quadratic map. In Section~\ref{sec:construction} we take for
one factor a three-dimensional algebra $\cP$ built from a symplectic plane; its multiplication operators by vectors of the plane are exactly the
operators that occur in Suttles' example. For the other factor we take an algebra built
from $\cP$ and from a linear space of nilpotent matrices. The map $F$ is one half of the squaring map on the even part of the tensor product, and the
$3\times3$ matrices
\[
\begin{pmatrix}0&\alpha&0\\-\beta&0&\alpha\\0&\beta&0\end{pmatrix},\qquad \alpha,\beta\in K,
\]
which form a non-triangularizable linear space of nilpotent matrices of the smallest possible size, are
responsible for the linear independence of the components. In Section~\ref{sec:inverse} we prove (a) and (b) in a more general
setting (Theorem~\ref{thm:general}). Simplicity is proved in Section~\ref{sec:simple} and assertion (d) in
Section~\ref{sec:orbits}.

\section{Preliminaries}\label{sec:prelim}

Let $V$ be a vector space of dimension $n$ and let $P\colon V\to V$ be a homogeneous polynomial map of
degree $d\ge 2$ with polarization $B$, so that $A_P=(V,B)$. We recall the
facts we need, with short proofs for the convenience of the reader; see \cite{Umirbaev19}.

For $x\in V$ let $L_x(v)=B(x,\ldots,x,v)$. Comparing coefficients of $s$ in
$P(x+sv)=B(x+sv,\ldots,x+sv)$ gives
\begin{equation}\label{eq:jac}
JP(x)v=d\,L_x(v).
\end{equation}
Hence $JP$ is nilpotent if and only if all operators $L_x$ are nilpotent, that is, $A_P$ is an \emph{Engel algebra}.

Put $V_0=V$ and $V_{j+1}=\spn B(V_j,\ldots,V_j)$. By the polarization formula, $V_{j+1}=\spn P(V_j)$. The algebra $A_P$ is
\emph{solvable} if $V_j=0$ for some $j$, and \emph{perfect} if $V_1=V$. Clearly, a nonzero perfect algebra
is not solvable. A linear relation $\sum c_iP_i=0$ among the components of $P$ means that $P(V)$ lies in the
kernel of the linear form $\sum c_ix_i$. Therefore
\begin{equation}\label{eq:perfect}
P_1,\ldots,P_n\ \text{are linearly independent}\iff A_P\ \text{is perfect}.
\end{equation}

An \emph{ideal} of $A_P$ is a subspace $I$ with $B(I,V,\ldots,V)\subseteq I$. The algebra is \emph{simple} if
$B\neq 0$ and its only ideals are $0$ and $V$. Since $V_1$ is an ideal, a simple algebra is perfect.

Finally, $P^{\circ j}(V)\subseteq V_j$ for all $j$, so solvability of $A_P$ implies $P^{\circ m}=0$ for some $m$. The
converse is false, because in forming $V_{j+1}$ one takes linear spans; see Remark~\ref{rem:zampieri}.

We shall use the following criterion.

\begin{lemma}\label{lem:criterion}
Let $t$ be a variable. Suppose that there is a polynomial map $G$ over $K[t]$ with
$G\circ(x-tP(x))=x$. Then $x-tP(x)$ is an automorphism over $K[t]$ and $JP$ is nilpotent.
\end{lemma}

\begin{proof}
The endomorphism of the Noetherian ring $K[t][x_1,\ldots,x_n]$ defined by $x-tP(x)$ is surjective by
assumption, hence bijective. By the chain rule, $\det(I-tJP)$ is a unit of $K[t,x_1,\ldots,x_n]$, so it is
a constant, and at $t=0$ it equals $1$. Thus the characteristic polynomial of $JP$ is $\lambda^n$.
\end{proof}

\section{The construction}\label{sec:construction}

\subsection{The algebra of a symplectic plane}
Let $\Pi=K^2$ with the standard symplectic form $\om(u,v)=u_1v_2-u_2v_1$. An algebra with product $[\cdot,\cdot]$ is \emph{anticommutative} if
$[a,a]=0$ for all $a$; the Jacobi identity is not assumed.

\begin{definition}\label{def:P}
Let $\cP=\Pi\oplus K\theta$ be the three-dimensional anticommutative algebra with
\[
[\theta,e]=e,\qquad [e,e']=\om(e,e')\,\theta\qquad(e,e'\in\Pi).
\]
It is $\mathbb{Z}/2$-graded, with $\cP_0=K\theta$ and $\cP_1=\Pi$.
\end{definition}

Let $e_1,e_2$ be the standard basis of $\Pi$. If one changes the single product $[\theta,e_2]=e_2$ to
$[\theta,e_2]=-e_2$, one obtains a three-dimensional simple Lie algebra. The algebra $\cP$ itself is not a Lie algebra:
\[
[[\theta,e_1],e_2]+[[e_1,e_2],\theta]+[[e_2,\theta],e_1]=2\theta .
\]
In return, $\Pi$ is an eigenspace of $\theta$ with a single eigenvalue, so the group $\SL_2(K)$, acting naturally on
$\Pi$ and fixing $\theta$, acts on $\cP$ by automorphisms.

We write elements of $\cP$ as $\tau=(u,h)=u+h\theta$ with $u\in\Pi$, $h\in K$. For $\tau=(u,h)$ and
$\tau'=(v,k)$ we have
\begin{equation}\label{eq:qs}
[\tau,\tau']=q(\tau,\tau')+s(\tau,\tau')\,\theta,\qquad
q(\tau,\tau')=hv-ku\in\Pi,\quad s(\tau,\tau')=\om(u,v)\in K .
\end{equation}
For $p\in\Pi$ let $a_p\colon\cP\to\cP$ be the operator $a_p\tau=[\tau,p]$, that is,
\begin{equation}\label{eq:ap}
a_p(u,h)=\bigl(hp,\ \om(u,p)\bigr).
\end{equation}

\begin{remark}\label{rem:suttles}
The quadratic map $(\tau,p)\mapsto(a_p\tau,0)$ on $\cP\oplus\Pi=K^5$ is, up to notation, the map
whose polarization algebra is Suttles' algebra \cite{Suttles72}; see
\cite[formula~(1) and Section~4]{Umirbaev19}. The operators $a_p$ will be the building blocks of $F$.
\end{remark}

\begin{lemma}\label{lem:key}
Let $p\in\Pi$ and $\tau,\tau'\in\cP$.
\begin{enumerate}
\item $a_p^2(u,h)=(\om(u,p)p,0)$ and $a_p^3=0$.
\item $q(a_p\tau,a_p\tau')=\om\bigl(p,q(\tau,\tau')\bigr)\,p$.
\item If $\sigma=(1-ta_p)\tau$ and $\sigma'=(1-ta_p)\tau'$, where $t$ is a scalar or a variable, then
\begin{equation}\label{eq:key}
q(\tau,\tau')=q(\sigma,\sigma')+t\,s(\sigma,\sigma')\,p .
\end{equation}
\end{enumerate}
\end{lemma}

\begin{proof}
(a) follows from \eqref{eq:ap} and $\om(p,p)=0$. For (b), with $\tau=(u,h)$ and $\tau'=(v,k)$ we get
\[
q(a_p\tau,a_p\tau')=\om(u,p)kp-\om(v,p)hp=\om(p,hv-ku)\,p .
\]
(c) Let $\sigma=(u,h)$ and $\sigma'=(v,k)$. By (a), $\tau=(1+ta_p+t^2a_p^2)\sigma=(u+t\widehat h p,\widehat h)$ with
$\widehat h=h+t\om(u,p)$, and similarly $\tau'=(v+t\widehat k p,\widehat k)$ with $\widehat k=k+t\om(v,p)$. Hence
\[
q(\tau,\tau')=\widehat h v-\widehat k u=hv-ku+t\bigl(\om(u,p)v-\om(v,p)u\bigr),
\]
and $\om(u,p)v-\om(v,p)u=\om(u,v)p$ is the standard identity for three vectors in a plane.
\end{proof}

Identity \eqref{eq:key} is the source of everything that follows: when $\tau$ and $\tau'$ are
transformed by the unipotent operator $1-ta_p$, the vector $q$ changes only by a multiple of $p$, and the
coefficient depends only on the transformed pair.

\subsection{Tensor products of anticommutative algebras}
If $\cL$ and $\cP$ are anticommutative algebras, then $\cL\ot\cP$ with the product
$(a\ot r)(b\ot r')=[a,b]\ot[r,r']$ is commutative, since both factors change sign. If both algebras are
$\mathbb{Z}/2$-graded, then the even part
\[
(\cL\ot\cP)_0=\cL_0\ot\cP_0\ \oplus\ \cL_1\ot\cP_1
\]
is a subalgebra. For the algebra $\cP$ of Definition~\ref{def:P} we have
$(\cL\ot\cP)_0=\cL_0\ot\theta\oplus\cL_1\ot e_1\oplus\cL_1\ot e_2$, and we write
\[
(y;w_1,w_2)=y\ot\theta+w_1\ot e_1+w_2\ot e_2,\qquad y\in\cL_0,\ w_1,w_2\in\cL_1 .
\]

\begin{proposition}\label{prop:square}
Let $\cL=\cL_0\oplus\cL_1$ be a $\mathbb{Z}/2$-graded anticommutative algebra. In $(\cL\ot\cP)_0$ we have
\begin{equation}\label{eq:square}
(y;w_1,w_2)^2=2\bigl([w_1,w_2];\ [y,w_1],\ [y,w_2]\bigr).
\end{equation}
The algebra $(\cL\ot\cP)_0$ is perfect if and only if $[\cL_1,\cL_1]=\cL_0$ and $[\cL_0,\cL_1]=\cL_1$. The group
$\SL_2(K)$ acts on it by automorphisms, through linear substitutions of the pair $(w_1,w_2)$.
\end{proposition}

\begin{proof}
We have $(y\ot\theta)^2=0$ and $(w_j\ot e_j)^2=0$, while $(w_1\ot e_1)(w_2\ot e_2)=[w_1,w_2]\ot\theta$ and
$(y\ot\theta)(w_j\ot e_j)=[y,w_j]\ot e_j$. This gives \eqref{eq:square}, and the square of the algebra is
$[\cL_1,\cL_1]\ot\theta\oplus[\cL_0,\cL_1]\ot\Pi$. The last assertion holds because $\SL_2(K)$ acts on
$\cP$ by graded automorphisms.
\end{proof}

We denote by $F_{\cL}$ the quadratic map on $\cL_0\oplus\cL_1\oplus\cL_1$ given by one half of the squaring map:
\begin{equation}\label{eq:FL}
F_{\cL}(y;w_1,w_2)=\bigl([w_1,w_2];\ [y,w_1],\ [y,w_2]\bigr).
\end{equation}
Its polarization algebra has the product $\tfrac12 zz'$, where $zz'$ is the product of $(\cL\ot\cP)_0$, and is isomorphic to
$(\cL\ot\cP)_0$ via $z\mapsto\frac12z$.

\subsection{Graded algebras from spaces of nilpotent matrices}
It remains to choose $\cL$. Let $Y$ be a finite-dimensional vector space and let $N_1,\ldots,N_r$ be linear operators on $Y$ of
rank two such that
\begin{equation}\label{eq:nil}
N(\gamma)=\gamma_1N_1+\cdots+\gamma_rN_r\ \text{ is nilpotent for all }\gamma\in K^r .
\end{equation}
Since $N_i$ has rank two, it factors through the plane $\Pi$:
\[
N_i=\lambda_i\mu_i,\qquad \mu_i\colon Y\to\Pi\ \text{surjective},\quad \lambda_i\colon\Pi\to Y\ \text{injective}.
\]

\begin{definition}\label{def:LN}
Let $\cL_N=Y\oplus\cP^r$, graded by $(\cL_N)_0=Y$ and $(\cL_N)_1=\cP^r$, with the anticommutative
product determined, for $y,y'\in Y$ and $\tau=(\tau_1,\ldots,\tau_r)$, $\tau'=(\tau_1',\ldots,\tau_r')\in\cP^r$, by
\begin{equation}\label{eq:LN}
[y,y']=0,\qquad
[y,\tau]=\bigl(a_{\mu_1(y)}\tau_1,\ldots,a_{\mu_r(y)}\tau_r\bigr),\qquad
[\tau,\tau']=\sum_{i=1}^r\lambda_i\,q(\tau_i,\tau_i').
\end{equation}
\end{definition}

The product is well defined because $q$ is alternating. We write $F_N$ for the quadratic map
\eqref{eq:FL} with $\cL=\cL_N$. It acts on the space $Y\oplus\cP^r\oplus\cP^r$ of dimension $\dim Y+6r$ by
\begin{equation}\label{eq:FN}
F_N(y;\tau,\tau')=\Bigl(\sum_{i}\lambda_iq(\tau_i,\tau'_i);\ \bigl(a_{\mu_i(y)}\tau_i\bigr)_i,\ \bigl(a_{\mu_i(y)}\tau_i'\bigr)_i\Bigr).
\end{equation}
One may think of $F_N$ as follows. The vector $y$ contains the parameters $p_i=\mu_i(y)$ of $r$ operators of Suttles' type. The $i$-th
operator acts simultaneously on $\tau_i$ and on $\tau_i'$, and the pairs $(\tau_i,\tau'_i)$ determine, through $q$,
the new value of $y$.

\subsection{The map \texorpdfstring{$F$}{F}}
Let $Y=K^3$, with coordinates $y=(a,b,c)$, let $r=2$, and put
\begin{equation}\label{eq:pencil}
N_1=\begin{pmatrix}0&1&0\\0&0&1\\0&0&0\end{pmatrix},\quad
N_2=\begin{pmatrix}0&0&0\\-1&0&0\\0&1&0\end{pmatrix},\quad
N(\alpha,\beta)=\alpha N_1+\beta N_2=\begin{pmatrix}0&\alpha&0\\-\beta&0&\alpha\\0&\beta&0\end{pmatrix}.
\end{equation}
Since
\[
N(\alpha,\beta)^2=\begin{pmatrix}\alpha\\0\\\beta\end{pmatrix}\begin{pmatrix}-\beta&0&\alpha\end{pmatrix},\qquad
N(\alpha,\beta)^3=0,
\]
condition \eqref{eq:nil} holds. On the other hand, $\ker N_1\cap\ker N_2=0$, so $N_1$ and $N_2$ cannot be brought
to strictly upper triangular form simultaneously. A linear space of nilpotent $2\times 2$ matrices has dimension at most one, so $3\times3$ is the smallest size for which this can happen. We use the factorizations
\begin{equation}\label{eq:factor}
\begin{aligned}
\mu_1(a,b,c)&=(b,c),&\quad \lambda_1(\xi,\eta)&=(\xi,\eta,0),\\
\mu_2(a,b,c)&=(-a,b),&\quad \lambda_2(\xi,\eta)&=(0,\xi,\eta).
\end{aligned}
\end{equation}

\begin{definition}\label{def:F}
We denote by $F$ the map $F_N$ defined by \eqref{eq:FN} and \eqref{eq:factor}, and by $\cL_F$ the corresponding nine-dimensional graded algebra
$\cL_N=Y\oplus(\cP\oplus\cP)$.
\end{definition}

Thus $F$ is defined on a space of dimension $3+6\cdot2=15$, and
\[
A_F\cong(\cL_F\ot\cP)_0 .
\]
Let us write $F$ in coordinates. Put $X_i=(\tau_i,\tau_i')=(u_i,h_i,v_i,k_i)\in\cP\oplus\cP$ and
\[
X_1=(x_1,\ldots,x_6),\qquad X_2=(x_7,\ldots,x_{12}),\qquad (a,b,c)=(x_{13},x_{14},x_{15}),
\]
so that $u_1=(x_1,x_2)$, $h_1=x_3$, $v_1=(x_4,x_5)$, $k_1=x_6$, and similarly for $X_2$. Then
\begin{equation}\label{eq:explicit}
\begin{aligned}
F_1&=x_3x_{14}, & F_7&=-x_9x_{13}, & F_{13}&=x_3x_4-x_1x_6,\\
F_2&=x_3x_{15}, & F_8&=x_9x_{14}, & F_{14}&=x_3x_5-x_2x_6+x_9x_{10}-x_7x_{12},\\
F_3&=x_1x_{15}-x_2x_{14}, & F_9&=x_7x_{14}+x_8x_{13}, & F_{15}&=x_9x_{11}-x_8x_{12},\\
F_4&=x_6x_{14}, & F_{10}&=-x_{12}x_{13}, &&\\
F_5&=x_6x_{15}, & F_{11}&=x_{12}x_{14}, &&\\
F_6&=x_4x_{15}-x_5x_{14}, & F_{12}&=x_{10}x_{14}+x_{11}x_{13}. &&
\end{aligned}
\end{equation}

\begin{remark}\label{rem:pencil}
The non-triangularizable space \eqref{eq:pencil} is closely related to the algebra $\cP$. Let $\phi\colon Y\to\cP$ be the linear
isomorphism $\phi(a,b,c)=\bigl((-a,c),\,b\bigr)$. A direct check gives
\[
\phi\,N(\alpha,\beta)\,\phi^{-1}=a_{(-\alpha,\beta)} .
\]
Hence $\{N(\alpha,\beta)\}$ is, up to conjugation, the space $\{a_p\mid p\in\Pi\}$ of operators from Suttles'
example. These operators are used twice: they transform the vectors $\tau_i,\tau_i'$, and they govern the
dependence of the new parameters on the old ones.
\end{remark}

\section{Polynomial inverse and linear independence}\label{sec:inverse}

\begin{theorem}\label{thm:general}
Let $N_1,\ldots,N_r$ be operators of rank two on $Y$ satisfying \eqref{eq:nil}, and let $F_N$ be the
quadratic map \eqref{eq:FN} on $V=Y\oplus\cP^r\oplus\cP^r$.
\begin{enumerate}
\item The map $x-tF_N(x)$ is a polynomial automorphism over $K[t]$. In particular, $JF_N$ is nilpotent and
$A_{F_N}$ is an Engel algebra.
\item The components of $F_N$ are linearly independent if and only if $N_1Y+\cdots+N_rY=Y$.
\end{enumerate}
\end{theorem}

\begin{proof}
(a) Let $(z;\sigma,\sigma')=(y;\tau,\tau')-tF_N(y;\tau,\tau')$ and put $p_i=\mu_i(y)$. By \eqref{eq:FN},
\begin{equation}\label{eq:system}
\sigma_i=(1-ta_{p_i})\tau_i,\qquad \sigma'_i=(1-ta_{p_i})\tau_i',\qquad
z=y-t\sum_i\lambda_iq(\tau_i,\tau_i').
\end{equation}
Put $\gamma_i=s(\sigma_i,\sigma_i')$. By \eqref{eq:key} and $\lambda_i(p_i)=\lambda_i\mu_i(y)=N_iy$,
\begin{equation}\label{eq:common}
\sum_i\lambda_iq(\tau_i,\tau_i')=\sum_i\lambda_iq(\sigma_i,\sigma_i')+t\,N(\gamma)y .
\end{equation}
Substituting this into \eqref{eq:system} we obtain
\[
\bigl(1-t^2N(\gamma)\bigr)y=z+t\sum_i\lambda_iq(\sigma_i,\sigma'_i).
\]
Here $\gamma$ and the right-hand side are polynomials in the coordinates of $(z;\sigma,\sigma')$ and $t$. Since $K$ is infinite,
\eqref{eq:nil} implies $N(\gamma)^{\dim Y}=0$ identically in $\gamma$. Consequently
\begin{equation}\label{eq:recover}
y=\sum_{j\ge0}t^{2j}N(\gamma)^j\Bigl(z+t\sum_i\lambda_iq(\sigma_i,\sigma_i')\Bigr)
\end{equation}
is a polynomial in $(z;\sigma,\sigma')$ and $t$. So are $p_i=\mu_i(y)$ and, by Lemma~\ref{lem:key}(a),
\[
\tau_i=(1+ta_{p_i}+t^2a_{p_i}^2)\sigma_i,\qquad \tau_i'=(1+ta_{p_i}+t^2a_{p_i}^2)\sigma_i' .
\]
We have found a polynomial left inverse of $x-tF_N(x)$, and Lemma~\ref{lem:criterion} applies.

(b) By \eqref{eq:perfect} and Proposition~\ref{prop:square} we have to decide when
$[\cP^r,\cP^r]=Y$ and $[Y,\cP^r]=\cP^r$. The vectors $q(\tau,\tau')$ fill $\Pi$, so
$[\cP^r,\cP^r]=\sum\lambda_i(\Pi)=\sum N_iY$. The second equality always holds. To see this, fix $i$ and consider
only elements $\tau\in\cP^r$ with $\tau_j=0$ for $j\ne i$. As $\mu_i$ is surjective, the elements $[y,\tau]$ give all vectors
$a_p\tau_i=(hp,\om(u,p))$ in the $i$-th copy of $\cP$, and these span $\cP$.
\end{proof}

If the space \eqref{eq:nil} is triangularizable, then $\sum N_iY\ne Y$ and the components of $F_N$ are dependent. Spaces
of nilpotent operators which are not triangularizable are therefore indispensable in this construction.

\begin{corollary}\label{cor:F}
The Jacobian matrix of the map $F\colon K^{15}\to K^{15}$ is nilpotent, $x-tF(x)$ is an automorphism over $K[t]$, and
the components of $F$ are linearly independent over $K$. In particular, the homogeneous dependence problem has a negative answer for quadratic maps.
\end{corollary}

\begin{proof}
For the matrices \eqref{eq:pencil} we have $N_1Y+N_2Y=K\times K\times0+0\times K\times K=Y$, and
Theorem~\ref{thm:general} applies. The independence can also be read off from \eqref{eq:explicit}: no monomial occurs
in two different components, and none of the components is zero.
\end{proof}

\begin{remark}\label{rem:n}
Counterexamples of degree two exist in every dimension $n\ge15$. Indeed, for $n>15$ one can take
$(F_1,\ldots,F_{15},x_1^2,x_{16}^2,\ldots,x_{n-1}^2)$. The Jacobian matrix of this map is block triangular with
nilpotent diagonal blocks, and the components are linearly independent.
\end{remark}

\section{Simplicity of the algebra \texorpdfstring{$A_F$}{AF}}\label{sec:simple}

By Corollary~\ref{cor:F}, $A_F$ is a perfect, hence nonsolvable, Engel algebra. We now show more. Write
\[
A_F=E_1\oplus E_2\oplus Y,\qquad E_i=\{X_i=(\tau_i,\tau_i')\}\cong\cP\oplus\cP .
\]
For $p\in\Pi$ let $A_p(\tau,\tau')=(a_p\tau,a_p\tau')$, and let $Q(\tau,\tau')=q(\tau,\tau')$. Then
\begin{equation}\label{eq:Fblock}
F(X_1,X_2,y)=\bigl(A_{\mu_1(y)}X_1,\ A_{\mu_2(y)}X_2,\ \lambda_1Q(X_1)+\lambda_2Q(X_2)\bigr).
\end{equation}
Let $Q(\cdot,\cdot)$ denote the symmetric bilinear polarization of the quadratic map $Q$:
\begin{equation}\label{eq:Qpol}
2Q(X,\widetilde X)=h\widetilde v+\widetilde hv-k\widetilde u-\widetilde ku,\qquad
X=(u,h,v,k),\ \widetilde X=(\widetilde u,\widetilde h,\widetilde v,\widetilde k).
\end{equation}
The products in $A_F$ are determined by
\begin{equation}\label{eq:products}
E_1E_2=0,\qquad Y^2=0,\qquad X_i\cdot\widetilde X_i=\lambda_iQ(X_i,\widetilde X_i),\qquad
y\cdot X_i=\tfrac12A_{\mu_i(y)}X_i .
\end{equation}
We collect some elementary facts:
\begin{enumerate}[label=\textup{(\roman*)}]
\item if $Q(X,\widetilde X)=0$ for all $\widetilde X$, then $X=0$;
\item for $p\neq0$ the kernel of $A_p$ has dimension two, and if $A_pX=0$ for all $p\in\Pi$, then $X=0$;
\item for $p\ne0$ the image of $A_p$ contains the vectors $(0,1,0,0)$ and $(0,0,0,1)$, which we call the
\emph{scalar axes}, and $\sum_{p}\im A_p=\cP\oplus\cP$.
\end{enumerate}
All of them follow at once from \eqref{eq:ap} and \eqref{eq:Qpol}.

\begin{theorem}\label{thm:simple}
The commutative Engel algebra $A_F$ is simple.
\end{theorem}

\begin{proof}
Let $I$ be a nonzero ideal of $A_F$. We first show that $I\cap Y\ne0$. This is clear if $I\subseteq Y$. Otherwise some
element $z=X_1+X_2+y_0$ of $I$ has $X_i\neq0$ for some $i$. By (ii) and the surjectivity of $\mu_i$ there is $y\in Y$
with $A_{\mu_i(y)}X_i\ne0$. Since $Y^2=0$, the element $2y\cdot z$ lies in $I\cap(E_1\oplus E_2)$, and its
$E_i$-component is nonzero. Multiplying it by a suitable element of $E_i$ and using (i), $E_1E_2=0$ and the
injectivity of $\lambda_i$, we get a nonzero element of $I\cap Y$.

Let $0\neq y\in I\cap Y$. As $\ker\mu_1\cap\ker\mu_2=0$, we have $\mu_i(y)\ne0$ for some $i$. Then $y\cdot E_i=\im
A_{\mu_i(y)}$ lies in $I$, so $I$ contains both scalar axes of $E_i$ by (iii). Since
$A_p(0,h,0,k)=(hp,0,kp,0)$, multiplying the scalar axes by $Y$ we get $E_i\subseteq I$. Hence
$\lambda_i(\Pi)=\spn E_i^2\subseteq I$.

Let $j\ne i$. By \eqref{eq:factor}, $\mu_2\lambda_1(\xi,\eta)=(-\xi,\eta)$ and $\mu_1\lambda_2(\xi,\eta)=(\xi,\eta)$. So $\mu_j$ maps
$\lambda_i(\Pi)$ onto $\Pi$, and by (iii) $I$ contains $\sum_p\im A_p=E_j$. Finally,
$Y=\lambda_1(\Pi)+\lambda_2(\Pi)\subseteq I$, and therefore $I=A_F$.
\end{proof}

The proof does not depend on the ground field, so $A_F$ stays simple under all field extensions.
Equivalently, $\{L_z\mid z\in A_F\}$ is a linear space of nilpotent $15\times15$ matrices which generates the
full matrix algebra $M_{15}(K)$. This should be compared with Engel's theorem for Lie algebras: a
finite-dimensional Lie algebra with nilpotent operators $\ad x$ is nilpotent.

\section{Iterates of \texorpdfstring{$F$}{F}}\label{sec:orbits}

If $A_F$ were solvable, some iterate of $F$ would vanish. The converse implication is false in general, so Theorem~\ref{thm:simple} gives no information on the iterates of $F$. We study
them directly.

For a point $z=(X_1,X_2,y)$ put
\[
y=(a,b,c),\qquad Q(X_1)=(U,V),\qquad Q(X_2)=(W,Z),\qquad \mathbf q=(U,V,W,Z).
\]
Denote by primes the corresponding quantities for $F(z)$. By \eqref{eq:Fblock} and Lemma~\ref{lem:key}(b),
$Q(A_pX)=\om(p,Q(X))\,p$. With $\mu_1(y)=(b,c)$ and $\mu_2(y)=(-a,b)$ this gives
\begin{equation}\label{eq:recurrence}
\begin{aligned}
y'&=(U,\ V+W,\ Z),\\
\mathbf q'&=(bD,\ cD,\ -aG,\ bG),\qquad D=bV-cU,\quad G=-aZ-bW .
\end{aligned}
\end{equation}
Thus the seven quantities $(y,\mathbf q)$ evolve under $F$ by themselves. If $(y,\mathbf q)$ is replaced by $(\kappa
y,\nu\mathbf q)$ with $\kappa,\nu\in K^*$, then $(y',\mathbf q')$ is replaced by $(\nu y',\kappa^2\nu\mathbf q')$. So we may
follow $y$ and $\mathbf q$ up to independent nonzero factors. We write $\sim$ for this equivalence.

\begin{lemma}\label{lem:four}
Let $\rho,\varsigma\in K$ with $\rho\varsigma(1-\varsigma^2)\neq0$, and suppose that
\[
(y,\mathbf q)\sim\bigl((-\rho,1,\rho),\,(0,1,\varsigma,0)\bigr).
\]
Then none of the next four pairs has $y=0$ or $\mathbf q=0$, and the fourth is of the same form with $(\rho,\varsigma)$
replaced by $(-\rho,\varsigma^{-2})$.
\end{lemma}

\begin{proof}
We apply \eqref{eq:recurrence} four times. In each row of the following table, common nonzero factors of $y$ and of $\mathbf q$ have been removed, and $D$, $G$ are
computed from that row.
\[
\renewcommand{\arraystretch}{1.2}
\begin{array}{c|c|c|c|c}
\text{step} & y & \mathbf q & D & G\\ \hline
0 & (-\rho,\,1,\,\rho) & (0,\,1,\,\varsigma,\,0) & 1 & -\varsigma\\
1 & (0,\,1,\,0) & (1,\,\rho,\,-\rho\varsigma,\,-\varsigma) & \rho & \rho\varsigma\\
2 & (1,\ \rho(1-\varsigma),\,-\varsigma) & (1,\,0,\,0,\,\varsigma) & \varsigma & -\varsigma\\
3 & (1,\,0,\,\varsigma) & (\rho(1-\varsigma),\,-\varsigma,\,1,\,-\rho(1-\varsigma)) & -\rho\varsigma(1-\varsigma) & \rho(1-\varsigma)\\
4 & (\rho,\,1,\,-\rho) & (0,\,1,\,\varsigma^{-2},\,0) & &
\end{array}
\]
The factors removed from $y$ in steps $1,2,3,4$ are $1+\varsigma$, $1$, $1$, $1-\varsigma$, and those removed from
$\mathbf q$ are $1$, $\rho$, $\varsigma$, $-\rho\varsigma^2(1-\varsigma)$. They are nonzero by assumption.
\end{proof}

\begin{theorem}\label{thm:orbit}
Let $z_*=(X_1,X_2,y)\in\mathbb{Z}^{15}$ be the point with
\[
X_1=(0,1,e_2,0),\qquad X_2=(0,1,2e_1,0),\qquad y=(-1,1,1).
\]
Then $F^{\circ m}(z_*)\neq0$ for all $m\ge1$. In particular, $F^{\circ m}\ne0$ for all $m\ge1$.
\end{theorem}

\begin{proof}
We have $Q(X_1)=e_2$ and $Q(X_2)=2e_1$. Hence $z_*$ has the parameters $(y,\mathbf q)=((-1,1,1),(0,1,2,0))$, which is
the form of Lemma~\ref{lem:four} with $(\rho,\varsigma)=(1,2)$. By induction, after $4j$ steps the parameters are
\[
\rho_j=(-1)^j,\qquad \varsigma_j=2^{(-2)^j}.
\]
As $K$ has characteristic zero, $\varsigma_j\notin\{0,1,-1\}$ for every $j$. So Lemma~\ref{lem:four}
can be applied again and again, and $y\ne0$ at every step.
\end{proof}

Theorem~\ref{thm:main} is now completely proved: (a) and (b) are Corollary~\ref{cor:F}, (c) is
Theorem~\ref{thm:simple}, and (d) is Theorem~\ref{thm:orbit}.

In $A_F$ we have $F(x)=x^2$. Define $x^{(0)}=x$ and $x^{(m+1)}=(x^{(m)})^2$, so that $x^{(m)}=F^{\circ m}(x)$. We call a commutative algebra \emph{weak nil} if, for every element $x$, there exists a positive integer $m=m(x)$ such that $x^{(m)}=0$.

\begin{corollary}\label{cor:notnil}
The algebra $A_F$ is not weak nil.
\end{corollary}

The last argument shows where the Engel condition falls short. In $A_F$ the principal powers $x(x(\cdots(xx)))$ of every element
vanish from some point on, but the iterated squares $x^2$, $x^2x^2$, $(x^2x^2)(x^2x^2)$ and so on need not. In a power-associative algebra there is no difference between them.

\section*{Use of AI}

OpenAI’s ChatGPT 6 was used for checking calculations and arguments, for literature
searches, and for editing. The authors have verified all statements and proofs and are
responsible for them, for the citations, and for the final presentation.


\begin{thebibliography}{99}
\sloppy

\bibitem{Albert48}
A.~A. Albert, Power-associative rings, \emph{Trans. Amer. Math. Soc.} \textbf{64} (1948), 552--593.

\bibitem{Alpoge26}
L.~Alp\"oge, A counterexample to the Jacobian conjecture in dimension three, announcement on X, July 19, 2026,
\url{https://x.com/__alpoge__/status/2079028340955197566}.

\bibitem{BCW}
H.~Bass, E.~H. Connell and D.~Wright, The Jacobian conjecture: reduction of degree and formal expansion of the
inverse, \emph{Bull. Amer. Math. Soc. (N.S.)} \textbf{7} (1982), no.~2, 287--330.

\bibitem{deBondt06}
M.~de Bondt, Quasi-translations and counterexamples to the homogeneous dependence problem, \emph{Proc. Amer.
Math. Soc.} \textbf{134} (2006), no.~10, 2849--2856.

\bibitem{deBondt07}
M.~de Bondt, Herbie: a cubic linear counterexample to the dependence problem, \emph{Acta Math. Vietnam.}
\textbf{32} (2007), no.~2--3, 233--241.

\bibitem{deBondt09}
M.~de Bondt, \emph{Homogeneous Keller maps}, Ph.D. thesis, Radboud University, Nijmegen, 2009.

\bibitem{deBondt17}
M.~de Bondt, Quadratic homogeneous polynomial maps $H$ and Keller maps $x+H$ with $3\le\operatorname{rk}JH\le4$,
preprint, 2017.

\bibitem{BondtEssen05}
M.~de Bondt and A.~van den Essen, The Jacobian conjecture: linear triangularization for homogeneous polynomial maps
in dimension three, \emph{J. Algebra} \textbf{294} (2005), no.~1, 294--306.

\bibitem{BondtYan14}
M.~de Bondt and D.~Yan, Triangularization properties of power linear maps and the structural conjecture,
\emph{Ann. Polon. Math.} \textbf{112} (2014), no.~3, 247--266.

\bibitem{CorreaHentzel09}
I.~Correa and I.~R. Hentzel, Commutative finitely generated algebras satisfying $((yx)x)x=0$ are solvable,
\emph{Rocky Mountain J. Math.} \textbf{39} (2009), no.~3, 757--764.

\bibitem{CHJP05}
I.~Correa, I.~R. Hentzel, P.~P. Julca and L.~A. Peresi, Nilpotent linear transformations and the solvability of
power-associative nilalgebras, \emph{Linear Algebra Appl.} \textbf{396} (2005), 35--53.

\bibitem{CorreaHentzelPeresi03}
I.~Correa, I.~R. Hentzel and L.~A. Peresi, On the solvability of the commutative power-associative nilalgebras of
dimension 6, \emph{Linear Algebra Appl.} \textbf{369} (2003), 185--192.

\bibitem{CorreaJulca09}
I.~Correa and P.~P. Julca, The Albert's problem in dimension eight, \emph{Int. J. Math. Game Theory Algebra}
\textbf{18} (2009), no.~3, 213--220.

\bibitem{Dniester}
\emph{Dniester notebook: unsolved problems in the theory of rings and modules}, 4th ed., Novosibirsk, 1993 (Russian).

\bibitem{DruzkowskiRusek85}
L.~M. Dru\.zkowski and K.~Rusek, The formal inverse and the Jacobian conjecture, \emph{Ann. Polon. Math.}
\textbf{46} (1985), 85--90.

\bibitem{Essen00}
A.~van den Essen, \emph{Polynomial automorphisms and the Jacobian conjecture}, Progress in Mathematics, vol.~190,
Birkh\"auser, Basel, 2000.

\bibitem{Gao26}
S.~Gao, Counterexamples to the Jacobian conjecture in dimensions greater than two, preprint,
\href{https://arxiv.org/abs/2608.00222}{arXiv:2608.00222} (2026).

\bibitem{Gerstenhaber60}
M.~Gerstenhaber, On nilalgebras and linear varieties of nilpotent matrices. II, \emph{Duke Math. J.} \textbf{27}
(1960), 21--31.

\bibitem{GerstenhaberMyung75}
M.~Gerstenhaber and H.~C. Myung, On commutative power-associative nilalgebras of low dimension, \emph{Proc. Amer.
Math. Soc.} \textbf{48} (1975), 29--32.

\bibitem{GorniZampieri96}
G.~Gorni and G.~Zampieri, Yagzhev polynomial mappings: on the structure of the Taylor expansion of their local
inverse, \emph{Ann. Polon. Math.} \textbf{64} (1996), no.~3, 285--290.

\bibitem{Gutierrez04}
J.~C. Guti\'errez Fern\'andez, On commutative power-associative nilalgebras, \emph{Comm. Algebra} \textbf{32}
(2004), no.~6, 2243--2250.

\bibitem{Gutierrez09}
J.~C. Guti\'errez Fern\'andez, Commutative finite-dimensional algebras satisfying $x(x(xy))=0$ are nilpotent,
\emph{Comm. Algebra} \textbf{37} (2009), no.~10, 3760--3776.

\bibitem{Gutierrez10}
J.~C. Guti\'errez Fern\'andez, On commutative nilalgebras of low dimension, \emph{Algebra Discrete Math.}
\textbf{9} (2010), no.~1, 16--30.

\bibitem{GutierrezGarcia16}
J.~C. Guti\'errez Fern\'andez and C.~I. Garcia, On commutative finite-dimensional nilalgebras, \emph{S\~ao Paulo J.
Math. Sci.} \textbf{10} (2016), no.~1, 104--121.

\bibitem{Hubbers94}
E.~Hubbers, \emph{The Jacobian conjecture: cubic homogeneous maps in dimension four}, Master's thesis, University of
Nijmegen, 1994.

\bibitem{MeistersOlech91}
G.~H. Meisters and C.~Olech, Strong nilpotence holds in dimensions up to five only, \emph{Linear and Multilinear
Algebra} \textbf{30} (1991), no.~4, 231--255.

\bibitem{QuinteroGutierrez17}
E.~O. Quintero Vanegas and J.~C. Guti\'errez Fern\'andez, Nilpotent linear spaces and Albert's problem, \emph{Linear
Algebra Appl.} \textbf{518} (2017), 57--78; Corrigendum, \emph{ibid.} \textbf{730} (2026), 313--317.

\bibitem{QuinteroGutierrez18}
E.~O. Quintero Vanegas and J.~C. Guti\'errez Fern\'andez, Power associative nilalgebras of dimension 9, \emph{J.
Algebra} \textbf{495} (2018), 233--263.

\bibitem{Sun14}
X.~Sun, Classification of quadratic homogeneous automorphisms in dimension five, \emph{Comm. Algebra} \textbf{42}
(2014), no.~7, 2821--2840.

\bibitem{Suttles72}
D.~A. Suttles, A counterexample to a conjecture of Albert, \emph{Notices Amer. Math. Soc.} \textbf{19} (1972), A-566.

\bibitem{Umirbaev19}
U.~Umirbaev, Polarization algebras and their relations, \emph{J. Commut. Algebra} \textbf{11} (2019), no.~3,
433--451.

\bibitem{WangYan26}
J.~Wang and D.~Yan, Linear dependence and tameness for homogeneous nilpotent-Jacobian maps in dimension four, preprint,
\href{https://arxiv.org/abs/2611.25630}{arXiv:2611.25630} (2026).

\bibitem{Wang80}
S.~S.-S. Wang, A Jacobian criterion for separability, \emph{J. Algebra} \textbf{65} (1980), 453--494.

\bibitem{Yagzhev80}
A.~V. Yagzhev, On Keller's problem, \emph{Siberian Math. J.} \textbf{21} (1980), no.~5, 747--754.

\bibitem{Yagzhev00}
A.~V. Yagzhev, Endomorphisms of polynomial rings and free algebras of different varieties, in: \emph{Proceedings of
Shafarevich Seminar, Moscow, 1999--2000}, issue 2, 15--47 (Russian).

\bibitem{YanBondt19}
D.~Yan and M.~de Bondt, The classification of some polynomial maps with nilpotent Jacobians, \emph{Linear Algebra
Appl.} \textbf{565} (2019), 287--308.

\bibitem{Zampieri08}
G.~Zampieri, Homogeneous polynomial invariants for cubic-homogeneous functions, \emph{Univ. Iagel. Acta Math.}
\textbf{46} (2008), 99--103.

\bibitem{ZSSS}
K.~A. Zhevlakov, A.~M. Slinko, I.~P. Shestakov and A.~I. Shirshov, \emph{Rings that are nearly associative}, Academic
Press, New York--London, 1982.

\end{thebibliography}
\end{document}